\documentclass[11pt,a4paper]{article}
\usepackage{header}

\AtBeginDocument{
}

\AtEndDocument{
  \bigskip
  \noindent Xiudi Tang \qquad \texttt{xiudi.tang@bit.edu.cn} \\
  \noindent Chenyu Zhang \qquad \texttt{3120251494@bit.edu.cn} \\
  {\footnotesize \textsc{\bitsms}}
 \par \bigskip 
}

\begin{document}

\title{Symmetric Lagrangian products and the Viterbo conjecture}

\author{Xiudi Tang and Chenyu Zhang}

\date{}

\maketitle

\begin{abstract}
  Let $K$ and $T$ be origin-symmetric convex bodies lying in conjugate Lagrangian subspaces.
  Combining the Gromov width theorem for polar products with the known cylindrical capacity bound, we show that all normalized symplectic capacities agree on $K\times T$. 
  We then give some examples illustrating the relations among origin-symmetry, product structure in a fixed Lagrangian splitting, and agreement of capacities. 
\end{abstract}

\section{Introduction} \label{sec:intro}

A normalized symplectic capacity is an invariant that is monotone under symplectic embeddings, homogeneous under dilations, and normalized on balls and cylinders.
Viterbo\cite{Vit} proposed two conjectures concerning the symplectic capacities of convex domains.
The strong Viterbo conjecture says all normalized symplectic capacities coincide on a bounded convex domain, and the weak conjecture says that every normalized symplectic capacity $c$ of a bounded convex domain $U$ satisfies $c(U) \leq \Pa{n! \Vol_{2n} (U)}^{1/n}$.

The Gromov width $\cG$ and the cylindrical capacity $\cZ$ are, respectively, the smallest and the largest normalized symplectic
capacities. 
Thus, for every $c$, $\cG (U) \leq c(U) \leq \cZ (U)$.
We define the volume capacity by $\cVol (U) = \Pa{n! \Vol_{2n} (U)}^{1/n}$, which is a symplectic capacity but is not normalized; it takes the value $\infty$ on cylinders.
It follows that the conjectures are equivalent to
\begin{equation*}
  \cG (U) = \cZ (U) \quad \text{(strong)}, \qquad \cZ (U) \leq \cVol(U) \quad \text{(weak)}.
\end{equation*}

The strong conjecture would imply the weak one since $\cG (U) \leq \cVol (U)$ for every domain of finite volume, even without convexity. 

Haim-Kislev and Ostrover~\cite[Theorem~1.3 and Proposition~1.4]{HKO} disproved both conjectures in every even dimension $2n \geq 4$.
For a smooth convex domain $U$, $\cEHZ (U)$ equals the least action of a closed characteristic on $\partial U$.
Their four-dimensional example is the interior of the Lagrangian product of a regular pentagon and its rotation through $\pi / 2$. For this domain, they proved $\cG (U) \leq \cVol (U) < c_{\mathrm{EHZ}} (U) \leq \cZ (U)$. 

However, the Viterbo conjecture in the origin-symmetric case remains an open problem. 
We consider Lagrangian products $K \times T$, where $K$ and $T$ are origin-symmetric convex bodies in the conjugate spaces $\R_q^n$ and $\R_p^n$. 
Artstein-Avidan, Karasev, and Ostrover~\cite[Remark~4.2]{AAKO} showed that the Hofer--Zehnder and cylindrical capacities of $K \times T$ have $c_{\mathrm{EHZ}} (K \times T) = c_Z (K \times T) = 4 \inrad_{T^\circ} (K)$, where $\inrad_{A} (B) = \max \Set{r \mmid rA \subset B}$ denotes the $A$-inradius of $B$, for any origin-symmetric $K$ and $n \geq 2$. 
OpenAI proved the polar product embedding theorem~\cite[Theorem~1.1]{OAI} which said $ \cG (K \times K^\circ) = 4$, which said that both conjectures hold for the polar product. 
Vicente~\cite[\S1.1]{Vicente} suggested that this theorem should imply agreement of capacities for independently chosen origin-symmetric factors. 

In \cref{sec:capacity-formula} of this paper, \cref{thm:strong-viterbo} prove that the strong Viterbo conjecture holds for origin-symmetric Lagrangian products. 
\cref{cor:weak-viterbo} then gives the weak Viterbo conjecture for this class. 
In \cref{sec:conclusion}, we discuss origin-symmetry, product structure in a fixed Lagrangian splitting, and agreement of capacities, and give examples in each case.

\section{Capacity formula and proof} \label{sec:capacity-formula}

We equip $(\R_q^n \times \R_p^n, \omega_0)$ with the standard symplectic form $\omega_0 = \sum_{j = 1}^n dq_j \wedge dp_j$.
A convex body is a compact convex set with nonempty interior.
The polar of an origin-symmetric convex body $K \subset \R_q^n$ is defined by
\begin{equation*}
  K^\circ = \Set{p \in \R_p^n \mmid \Braket{q, p} \leq1 \text{ for all }q \in K}.    
\end{equation*}

\begin{lemma}\label{lem:lower-bound}
  Let $n \geq1$, and let $K \subset \R_q^n$ and $T \subset \R_p^n$ be origin-symmetric convex bodies.  
  Then $\cG$ satisfies$\cG (K \times T)\geq 4\inrad_{K^{\circ}} (T).$\label{eq:geq}
\end{lemma}

\begin{proof}
  When $n = 1$, the interior of $K \times K^\circ$ is a rectangle of area $4$. An area-preserving diffeomorphism to the open disk of the same area gives $\cG (K \times K^\circ) = 4$.

  When $n \geq 2$, \cite[Theorem~1.1]{OAI} gives $\cG (K \times K^\circ) = 4$.
  Denote $r = \inrad_{K^{\circ}} (T)$. By the definition of $\inrad_{K^{\circ}} (T)$, $K\times r K^\circ \subseteq K \times T$.
  The map $D_r (q, p) = (q, r p)$ satisfies $D_r^* \omega_0 = r \omega_0$ and can be written as the composition of the scaling map $(q, p) \mapsto (\sqrt r \,q, \sqrt r \,p)$ and the symplectic map $(q, p) \mapsto (q / \sqrt r, \sqrt r \,p)$.
  Therefore, 
  \begin{equation*}
    \cG (K \times T) \geq \cG (K \times rK^ \circ) = r \cG (K \times K^ \circ) = 4r.
  \end{equation*}

  By the definition of $r = \inrad_{K^\circ} (T)$, some translate of $rK^\circ$ is contained in $T$. Monotonicity and translation invariance of $\cG$ therefore give the inequality.
  For the first equality, the symplectic map preserves $\cG$, and the dilation multiplies it by $r$ by quadratic homogeneity. 
\end{proof}

\begin{lemma}[{\cite[Remark~4.2]{AAKO}}]\label{lem:upper-bound}
  Let $n \geq 1$, and let $K \subset \R_q^n$ and $T \subset \R_p^n$ be origin-symmetric convex bodies.
  Then $\cZ$ satisfies $\cZ (K \times T)\leq 4 \inrad_{K^{\circ}} (T).$\label{eq:leq}
\end{lemma}

The two lemmas yield the following theorem.

\begin{theorem}\label{thm:strong-viterbo}
  Let $n \geq 1$, and let $K \subset \R_q^n$ and $T \subset \R_p^n$ be origin-symmetric convex bodies.
  The strong Viterbo conjecture holds for the Lagrangian product $K \times T$.
\end{theorem}

\begin{proof}
  Combining \cref{lem:lower-bound,lem:upper-bound}, we obtain
  \begin{equation*}
    4 \inrad_{K^{\circ}} (T) \leq \cG (K\times T) \leq \cZ (K \times T) \leq 4 \inrad_{K^{\circ}} (T),
  \end{equation*}
which means $\cG (K \times T) = c_Z (K \times T) = 4 \inrad_{K^{\circ}} (T)$.  
\end{proof}

\begin{corollary}\label{cor:weak-viterbo}
  Under the hypotheses of \cref{thm:strong-viterbo}, the weak Viterbo conjecture also holds for $K \times T$.
\end{corollary}

\begin{example}[Boxes]
  Let $K = \prod_{i = 1}^n [-a_i,a_i]$ and $T = \prod_{i = 1}^n [-b_i,b_i]$, with all $a_i, b_i>0$.
  The vertices of $K^\circ$ are $\pm e_i/a_i$, where $e_i$ are the standard basis vectors.
  Thus $sK^\circ \subseteq T$ precisely when $s \leq a_i b_i$ for each $i$, and \cref{thm:strong-viterbo} gives
  \begin{equation*}
    \cG (K \times T) = \cZ (K \times T) = 4\min_{1 \leq i \leq n}a_i b_i.
  \end{equation*}
\end{example}

\section{Conclusions}\label{sec:conclusion}

For $\R^{2n} = \R_q^n \times \R_p^n$, we consider the following four families, with all capacities evaluated on interiors:
\begin{equation*}    
  \begin{aligned}
    \calC &= \Set{X \subset \R^{2n} \mmid X \text{ is a convex body}}, \\
    \calV &= \Set{X \in \calC \mmid \cG (X) = \cZ (X)}, \\
    \calS &= \Set{X \in \calC \mmid X \text{ is an origin-symmetric body}}, \\
    \calL &= \Set{K \times T \mmid K \subset \R_q^n,\ T \subset \R_p^n \text{ are convex bodies}}.
  \end{aligned}
\end{equation*}

Precisely on $\calV$, all normalized symplectic capacities agree. 
For compact planar sets $K,T$ with nonempty interiors, $K \times T\in\calL$ if and only if both factors are convex: convexity passes to products and to their coordinate projections.
For convex factors, $K \times T \in \calL \cap \calS$ if and only if both factors are origin-symmetric. 
Thus $\calL$ and $\calS$ describe the given body in the fixed coordinates, even when its interior has other symplectomorphic representatives. 

The families $\calS$, $\calL$, and $\calV$ are closed in the Hausdorff topology on $\calC$. 
The family $\calS$ is closed because reflection through the origin preserves Hausdorff convergence. 
For $\calL$, continuity of coordinate projections and Cartesian products ensures that the limit is again the product of its projections in the fixed Lagrangian splitting. 
Finally, $\calV$ is closed because the Gromov width and the cylindrical capacity are continuous on $\calC$, so their equality passes to the limit.

\begin{figure}[htbp]
  \centering
  \begin{tikzpicture}[x=1.14cm,y=1cm,text=ink,
    witness/.style={align=center,font= \small,inner sep=1.6pt},
    setlabel/.style={font= \small,inner sep=1.5pt}]
    \def\universe{(-5.65,-4.12) rectangle (5.65,3.50)}
    % S intersect L = [-.85,.85] x [-1.40, 1.53], a subset of V.
    \def\symset{(-5.00,-1.40) rectangle (.85,2.32)}
    \def\prodset{(-.85,-1.65) rectangle (5.00, 1.53)}
    \def\agreeset{(-3.08,-3.48) rectangle (3.08,1.53)}
    \begin{scope}
      \clip\symset;
      \fill[even odd rule,pattern=north east lines,pattern color=sym]
        \universe \agreeset;
    \end{scope}
    \draw[sym,line width=1pt]\symset;
    \draw[agree,line width=1.2pt]\agreeset;
    % On the shared upper edge both the green solid and brown dashed
    % outlines are visible; draw the dashed outline last.
    \draw[prod,line width=1pt]\prodset;
    \draw[ink,line width=.7pt]\universe;
    \node[anchor=west,font=\small] at (-5.43,3.14) {$\calC$ \enspace Convex bodies in $\mathbb R^{2n}$};
    \node[setlabel,text=sym] at (-2.10,2.65) {$\calS$ \enspace Origin-symmetric};
    \node[setlabel,text=prod] at (3.10, 1.85) {$\calL$ \enspace Lagrangian products};
    \node[setlabel,text=agree] at (0,-3.84) {$\calV$ \enspace All normalized capacities agree};
    \node[witness, fill=white] at (-4.04,.60) {Open?};
    \node[witness] at (4.04,.60) {$P \times RP$};
    \node[witness] at (-1.97,-.15) {Round ball $B$};
    \node[witness] at (0,-.15) {$Q \times Q$};
    \node[witness] at (1.97,-.15) {$A \times \diamond(a_1,a_2)$};
    \node[witness] at (0,-2.70) {$ \operatorname{conv} \Pa{B \cup[0,2e_{q_2}]}$};
    \node[witness] at (4.28,-2.90) {Truncated\\ $P\times RP$};
  \end{tikzpicture}
  \caption{$\calS$, $\calV$, $\calL$ in $\calC$ with some examples}\label{fig:regions}
\end{figure}

\paragraph{The intersection $\calS \cap \calV \cap \calL$.}
\cref{thm:strong-viterbo} in this paper gives $\calS \cap \calV \cap \calL = \calS \cap \calL$ and $(\calS \cap \calL) \setminus \calV = \emptyset$. 
For example, $Q = [-1,1]^2$ gives $Q\times Q$ in the triple intersection, with common capacity $4$.

\paragraph{Nonsymmetric products in $(\calL \cap \calV) \setminus \calS$.}
Let $A \subset \mathbb R_q^2$ be any axis-parallel square. 
For $a_1, a_2 \in [0, 1]$, set
\begin{equation*}
  \diamond(a_1, a_2) = \operatorname{conv} \Pa{(\Set{a_1} \times [0, 1]) \cup ([0, 1] \times \Set{a_2})} \in \R_q^2.
\end{equation*}

Rudolf~\cite[Theorem~1.3(ii)]{Rudolf} proved that the interior of each product $A \times \diamond(a_1,a_2)$ is symplectomorphic to a four-dimensional ball.
All these products belong to $(\calL \cap \calV) \setminus \calS$.

\paragraph{The two nonproduct regions in $\calV$.}
Write
\begin{equation*}
  B = \Set{x \in \R^{2n} \mmid \Abs{x} \leq 1} \text{ and } Z = \Set{(q, p) \mmid q_1^2+p_1^2 \leq 1}.
\end{equation*}
If $X$ is a convex body satisfying $B \subseteq X \subseteq Z$, then every normalized symplectic capacity takes the value $\pi$ on $X$, by monotonicity and normalization.
The ball $B$ gives an example in $(\calV \cap \calS) \setminus \calL$.
For $\calV \setminus(\calS \cup \calL)$ take $D = \operatorname{conv} \Pa{B \cup [0, 2e_{q_2}]} \in \R^4$, where $e_{q_i}, e_{p_i}$ denote the coordinate unit vectors. 
Both $B$ and $D$ lie between $B$ and $Z$. 
Their $q$- and $p$-projections contain $e_1 = (1, 0)$, so a Cartesian product with those projections would contain $(e_1, e_1)$,
which lies outside $Z$. 
Thus neither body is in $\calL$.
The unique maximizer and minimizer of $p_1$ on $D$ are $e_{p_1}$ and $-e_{p_1}$. 
A central reflection would interchange them and hence have center $0$, whereas $2e_{q_2} \in D$ and $-2e_{q_2} \notin D$.

\paragraph{Nonsymmetric products in $\calL \setminus(\calV \cup \calS)$.}
Let $P \in \R^2$ be a regular pentagon centered at the origin and $R$ the clockwise quarter-turn in the plane. 
The product $W = P \times RP$ is not origin-symmetric, since its projection $P$ has no center of symmetry.
Haim-Kislev and Ostrover\cite[Proposition~1.4 and proof of Theorem~1.3]{HKO} established the strict inequality on the right in
\begin{equation*}
  \cG (W) \le \cVol (W) < \cEHZ (W) .    
\end{equation*}

The first inequality follows from the volume of an embedded ball.
Consequently $W \notin \calV$.

\paragraph{The exterior region $\calC \setminus(\calS \cup \calV \cup \calL)$.}
Let $X \in \calC \setminus \calV$. 
Since $\calV$ is closed, $\calC \setminus \calV$ is open, so $X$ has a neighborhood $\mathcal{U} \subset \calC \setminus \calV$. 
It then suffices to find a convex body in $\mathcal{U}$ that lies in neither $\calS$ nor $\calL$.

For an explicit family, truncate a single vertex of the pentagon product $W = P \times RP$ of Haim-Kislev and Ostrover~\cite{HKO}. Every sufficiently shallow truncation $W'$ remains outside $\calV$ and retains both projections $P$ and $RP$. 
The projection $P$ rules out central symmetry, and $W' \subsetneq P \times RP$ rules out a product in the fixed splitting.
Hence $W' \in \calC \setminus (\calS \cup \calV \cup \calL)$.

\paragraph{The region $\calS \setminus (\calV \cup \calL)$.}
\cref{thm:strong-viterbo} places every origin-symmetric Lagrangian product in $\calV$. 
Thus this region equals $\calS \setminus \calV$. 
Its emptiness is equivalent to the strong Viterbo conjecture restricted to origin-symmetric convex bodies in $\R^{2n}$.

\begin{conjecture}[Origin-symmetric Viterbo conjectures]
  Let $U \subset \R^{2n}$ be an origin-symmetric convex body. 
  Then 
  \begin{equation*}
    \cG (U) = \cZ (U) \quad \text{(strong)}, \qquad \cZ (U) \leq \cVol(U) \quad \text{(weak)}.
  \end{equation*}
\end{conjecture}

Gardner~\cite[pp.~39--40]{Gardner} stated both conjectures for origin-symmetric convex bodies.
Haim-Kislev and Ostrover~\cite[\S1.1(i), Question~1]{HKO} explicitly asked whether the volume--capacity inequality holds for this class. 
Both questions remain open in general.

\section*{Statement on the use of artificial intelligence}

We discovered \cref{thm:strong-viterbo} through discussions with ChatGPT (GPT-6.2 Astra) and subsequently wrote the full manuscript.
We used the model to improve the language in parts of the manuscript and to generate an initial draft of the figure.
The authors take full responsibility for the mathematical arguments and the final presentation.

\end{document}